\documentclass[12pt]{article}

\usepackage[utf8]{inputenc}
\usepackage[table]{xcolor}
\usepackage{titlesec}
\usepackage[bookmarks,breaklinks,colorlinks=true,allcolors=blue]{hyperref}
\usepackage[square,numbers]{natbib}
\usepackage{geometry}
\usepackage{amsmath}
\usepackage[skip=5pt plus 1pt]{parskip}
\usepackage{amsthm}
\usepackage{mathtools}
\usepackage{thmtools}
\usepackage{amssymb}
\usepackage{enumitem}

\titleformat{\section}[block]{\color{black}\normalfont\Large\bfseries}{\thesection.}{.5em}{\Large}
\titleformat{\subsection}[block]{\color{black}\normalfont\large\bfseries}{\thesubsection.}{.5em}{\large}

\newcommand{\cabeceraespecial}{\normalfont\bfseries}
\declaretheoremstyle[spaceabove=\medskipamount,spacebelow=\medskipamount,headfont=\cabeceraespecial,notefont=\cabeceraespecial,notebraces={(}{)},bodyfont=\normalfont\itshape,postheadspace=1em,numberwithin=section,headindent=0pt,headpunct={.}]{importante}
\declaretheoremstyle[spaceabove=\medskipamount,spacebelow=\medskipamount,headfont=\cabeceraespecial,notefont=\cabeceraespecial,notebraces={(}{)},bodyfont=\normalfont\itshape,postheadspace=1em,numberwithin=section,headindent=0pt,headpunct={.}]{semiimportante}
\declaretheoremstyle[spaceabove=\medskipamount,spacebelow=\medskipamount,headfont=\normalfont\itshape,notefont=\normalfont,notebraces={(}{)},bodyfont=\normalfont,postheadspace=1em,numberwithin=section,headindent=0pt,headpunct={.}]{normal}
\declaretheoremstyle[spaceabove=\medskipamount,spacebelow=\medskipamount,headfont=\normalfont\cabeceraespecial,notefont=\normalfont,notebraces={(}{)},bodyfont=\normalfont,postheadspace=1em,headindent=0pt,headpunct={.},numbered=no,qed=$\square$]{demostracion}

\declaretheorem[name=Remark, style=semiimportante]{remark}
\declaretheorem[name=Corollary, style=semiimportante, numberlike=remark]{corollary}
\declaretheorem[name=Proposition, style=semiimportante, numberlike=remark]{proposition}
\declaretheorem[name=Lemma, style=semiimportante, numberlike=remark]{lemma}
\declaretheorem[name=Example, style=normal, numberlike=remark]{example}
\declaretheorem[name=Theorem, style=importante, numberlike=remark]{theorem}
\declaretheorem[name=Definition, style=importante, numberlike=remark]{definition}

\declaretheorem[name=Proof, style=demostracion]{proof}
\numberwithin{equation}{section}
\def\into{\int_\Omega}
\def\al{\alpha}
\def\be{\beta}
\def\ga{\gamma}
\def\de{\delta}
\def\ep{\varepsilon}
\def\om{\omega}
\def\Om{\Omega}
\def\la{\lambda}
\def\ph{\varphi}
\def\si{\sigma}
\def\RR{\mathbb R}
\def\CC{\mathbb C}
\def\NN{\mathbb N}
\def\L{\mathcal{L}}
\def\M{\mathcal{M}}
\def\beq{\begin{equation}}
\def\eeq{\end{equation}}
\DeclareMathOperator*{\essinf}{ess\,inf}
\DeclareMathOperator{\Ker}{Ker}
\DeclareMathOperator{\Ran}{Ran}

\title{A characterization of the strong maximum principle for non-symmetric nonlocal operators on measure spaces}
\author{Ana Casado-S\'anchez\thanks{Dpto. EDAN and IMUS, Univ. de Sevilla, Avd. Reina Mercedes s/n, 41012 Sevilla, Spain. E-mail: \texttt{acasado2@us.es} (corresponding author).}
\and M\'onica Molina-Becerra\thanks{Dpto. Matem\'atica Aplicada II, Escuela Polit\'ecnica Superior and IMUS, Univ. de Sevilla, C/ Virgen de \'Africa 7, 41011 Sevilla, Spain. E-mail: \texttt{monica@us.es}.}
\and Antonio Su\'arez\thanks{Dpto. EDAN and IMUS, Univ. de Sevilla, Avd. Reina Mercedes s/n, 41012 Sevilla, Spain. E-mail: \texttt{suarez@us.es}.}}
\date{}

\begin{document}
\setlength{\parskip}{5pt plus 1pt}
\maketitle

\begin{abstract}
Nonlocal dispersal operators $Lu=au-\into k(\cdot,y)u(y)\,d\mu(y)$ describe the movement of individuals in population dynamics allowing jumps and they are the linear part of nonlinear models such as the nonlocal logistic equation. The positive steady states of these models are usually obtained by sub- and supersolution methods, which require positive principal eigenfunctions and maximum principles. We study these operators for non-symmetric kernels $k\geq0$ on general measure spaces, which include, for instance, continuous habitats, networks of patches and habitats formed by regions of different dimension. By employing a perturbation approach to the classic Krein--Rutman theorem, valid in general ordered Banach spaces, so that equations and systems are treated in the same framework, we establish the existence of a principal eigenvalue with nonnegative eigenfunctions. The positivity of these eigenfunctions is closely related to the strong maximum principle. Our main result is precisely a characterization of the strong maximum principle: it holds if and only if the kernel is irreducible, a connectivity condition which does not require the positivity of the kernel near the diagonal, and in this case the principal eigenfunction is positive and simple. We also give sufficient conditions for a restrictive strong maximum principle, which provides uniform positive lower bounds.


\end{abstract}

\section*{Highlights}
\begin{itemize}
	\item We characterize the strong maximum principle for general kernels via irreducibility.
	\item The usual kernel positivity near the diagonal is no longer required.
	\item We prove a Krein--Rutman type theorem in general ordered Banach spaces.
	\item Without irreducibility, Jordan blocks may appear in the principal eigenspace.
	\item We unify nonlocal diffusion models in a general measure space framework.
\end{itemize}
\section{Introduction}\label{sec:intro}

To model complex biological processes like colonization and migration, non-local integral operators are used instead of the Laplacian to account for jump movements between non-adjacent locations \cite{hutson, AMRT2008}. A typical stationary model reads

\beq\label{eqmodel}
a_0(x)u(x)-\into\big(k(x,y)u(y)-k(y,x)u(x)\big)\,d\mu(y)=F(x,u),\qquad u\geq0,\quad\hbox{a.e. }\Om,
\eeq
where $(\Om,\M,\mu)$ is a measure space, $k$ is a nonnegative kernel, not necessarily symmetric, and $F$ is a Carath\'eodory function.

Problems of this type typically arise in population dynamics (see \cite{hutson}). In this context, $\Om$ represents an ecosystem and $u(x)$ describes the density of individuals of a given population at the point $x$. Moreover, $\into k(x,y)u(y)\,d\mu(y)$ represents the influx of individuals arriving at $x$, while $\into k(y,x)u(x)\,d\mu(y)$ accounts for the individuals leaving $x$. Thus $k(x,y)$ is the rate at which individuals move from $y$ to $x$, and dispersal neither creates nor destroys individuals. The coefficient $a_0\geq0$ is a linear reaction term, typically a mortality rate, while $F$ contains the growth of the population, for instance $F(x,u)=\la(x)u-\nu(x)u^p$, $p>1$, in the logistic case, where $\la$ is the growth rate of the population and $\nu$ is the intraspecific competition rate. Symmetry of $k$ means that moving from $y$ to $x$ is as likely as moving from $x$ to $y$. This is natural for isotropic dispersal, but it fails for species carried by currents or winds, for migrations along preferred routes, or for landscapes in which some patches send individuals to others without receiving them back.

By defining
\beq\label{defa}
\hat k(x):=\into k(y,x)\,d\mu(y),\qquad a:=a_0+\hat k,
\eeq
problem \eqref{eqmodel} can be rewritten as
$$a(x)u(x)-\into k(x,y)u(y)\,d\mu(y)=F(x,u),\qquad u\geq0,\quad\hbox{a.e. }\Om.$$
From now on, we denote by $L$ the operator
\beq\label{eqL}
Lu:=a(x)u(x)-\into k(x,y)u(y)\,d\mu(y).
\eeq

Operators of this form are the object of this paper. They are the linear part of a wide class of nonlocal population models: logistic equations \cite{GMRossi2009, SunLiWang2015, Coville2015, Sun2021, RBSG2022, Sun2025}, other nonlinearities \cite{CMS1}, and systems of cooperating \cite{BaoShen2017, SuWangZhang, WangZhang2025, unbounded} or competing species \cite{BaiLi2015, HetzerNguyenShen2012, DuNiShi2025}. The nonnegative solutions of $Lu=F(x,u)$ are the steady states of these models, and their existence and positivity describe the persistence or extinction of the species \cite{CantrellCosner2003, Murray2002}.

Unlike local problems, nonlocal problems lack compactness: $L$ does not regularize and $L^{-1}$ is not compact. As a consequence, techniques such as Schauder-type fixed point arguments or global bifurcation results are no longer available. Moreover, when $k$ is not symmetric, $L$ is not self-adjoint, so variational methods, such as the characterization of the principal eigenvalue by a Rayleigh quotient or the Dirichlet form structure used in the symmetric case \cite{CMS1}, cannot be used either. The usual tool is then the method of sub- and supersolutions, which needs two linear ingredients: \emph{maximum principles}, which make the monotone iteration preserve the order and the solutions positive, and \emph{positive subsolutions}, typically $\ep\ph$ with $\ph$ a positive principal eigenfunction of the linearized operator. Hence two questions are fundamental:
\begin{center}
	\emph{When does $L$ have a principal eigenvalue with a positive eigenfunction?}\\
	\emph{When does $L$ satisfy the strong maximum principle?}
\end{center}

For continuous kernels on bounded domains of $\RR^N$, the principal eigenvalue has been studied extensively; see \cite{GMRossi2009b, Coville2010, ShenXie2015, bercovo, LiCovilleWang2017} and, for systems, \cite{BaoShen2017, SuWangZhang, WangZhang2025, unbounded}. In metric measure spaces, the principal eigenvalue and maximum principles were studied in \cite{Silvia1, RB2022}. In these works, the strong maximum principle is derived from the positivity of the kernel near the diagonal, typically
\beq\label{condball}
\exists\, c_0>0,\ \exists\, \ep_0>0:\quad k(x,y)\geq c_0\quad\hbox{ for } x,y\in\Om,\ |x-y|<\ep_0,
\eeq
which requires a metric structure on $\Om$ and therefore does not apply directly to more general settings, such as, for instance, discrete or hybrid habitats. Moreover, it excludes kernels vanishing on the diagonal. In \cite{CMS1} we treated symmetric kernels on general measure spaces; there, the operator is self-adjoint and the strong maximum principle was characterized through a partition of $\Om$ into classes of connected points. None of these tools is available for non-symmetric kernels.

The abstract measure space allows us to treat many situations at once: the Lebesgue measure on a domain of $\RR^N$ gives the classical dispersal operators; a weighted counting measure on a finite set gives networks of patches, where $L$ is a matrix; and combinations of both give habitats formed by regions of different dimension.

In this paper we answer the two questions above for non-symmetric kernels on general measure spaces. Since neither compactness nor variational arguments are available, we develop an abstract spectral approach based on the Krein--Rutman theorem, and we characterize the strong maximum principle through the way in which the kernel connects the habitat. More precisely, our main contributions are the following:
\begin{enumerate}[label=(\roman*)]
	\item \emph{A Krein--Rutman type theorem and the principal eigenvalue in a general framework} (Theorems \ref{exiAupo} and \ref{lemdicot}). The classical Krein--Rutman theorem \cite{KreinRutman, deimling} provides a positive eigenvector for compact positive operators, but it cannot be applied to $L^{-1}$, which is not compact, since $L=A-T$ with $A$ the multiplication by $a$ and $T$ the compact integral operator. We overcome this difficulty by perturbing $L-\la_pI$ in the direction of $A-\la_pI$. The result holds in general ordered Banach spaces, so equations and systems are covered in the same framework, and it requires neither symmetry nor irreducibility. As a consequence, we recover in our general setting the known facts that $\la_p(L)\leq\essinf a$ and that, if this inequality is strict, $\la_p(L)$ is an eigenvalue with nonnegative eigenfunctions (see, for instance, \cite{BatesZhao, Coville2010}).
	\item \emph{A characterization of the strong maximum principle} (Theorem \ref{Teocar}), which is our main result. It holds if and only if the kernel is irreducible, that is, if no region of the habitat is closed under the movement of individuals. This condition is necessary and sufficient, it does not require the positivity of the kernel near the diagonal, and, for networks, it reduces to the irreducibility of the transition matrix. Under it, the principal eigenfunction is positive and simple (Corollary \ref{corautof}); without it, Jordan blocks may appear (Example \ref{exred}).
	\item \emph{A restrictive strong maximum principle}, in which nonnegative supersolutions are bounded below by a positive constant, a property which is useful in comparison arguments. We show that it is strictly stronger than the strong maximum principle (Example \ref{remcontra}), and we give sufficient conditions for it (Lemma \ref{lem:smp_sufficient} and Proposition \ref{ppmf}) which allow kernels vanishing on the diagonal (Example \ref{exabs}).
\end{enumerate}

The paper is organized as follows. In Section \ref{sec:abstract}, after recalling a positivity criterion for the inverse of $A-T$ (Lemma \ref{Lemlpvs1}) and defining the principal spectral value (Definition \ref{defilap}), we show that it is an eigenvalue as soon as the spectral values of minimal modulus are eigenvalues (Lemma \ref{Lemlpvs2}), and we prove our Krein--Rutman type theorem (Theorem \ref{exiAupo}). In Section \ref{sec:nonlocal} we apply it to the nonlocal operator \eqref{eqL}: we prove the weak maximum principle and the existence of nonnegative principal eigenfunctions (Theorem \ref{lemdicot}), a comparison principle for the principal spectral value (Lemma \ref{compau}), and we extend to our framework two known properties of the principal eigenvalue, its Lipschitz dependence on the potential (Proposition \ref{corplip}) and its monotonicity with respect to the domain (Proposition \ref{Cordome}). In Section \ref{sec:mp} we prove the characterization of the strong maximum principle (Theorem \ref{Teocar}), we deduce the positivity and simplicity of the principal eigenfunction (Corollary \ref{corautof}), and we study the restrictive strong maximum principle (Lemma \ref{lem:smp_sufficient} and Proposition \ref{ppmf}).

\section{A Krein--Rutman type theorem for non-compact operators in ordered Banach spaces}\label{sec:abstract}

In this section we obtain the existence of principal eigenvectors for operators of the form $A-T$ in ordered Banach spaces, where $A$ is not compact and $T$ is a compact perturbation. Since the inverse of such operators is not compact, the classical Krein--Rutman theorem does not apply, and we adapt its proof to this structure. Throughout, $\si(L)$ denotes the spectrum of an operator $L$, and $\rho(L)$ its spectral radius.

In what follows, $X$ is a Banach space (for instance $X=L^2_\mu(\Om)$ or $X=L^2_\mu(\Om)^n$, so that systems are included in this framework) and $K\subset X$ a nonempty closed convex cone. Following the Krein--Rutman theory, we also take the cone such that $K\cap(-K)=\{0\}$. We recall the following definitions (see \cite{deimling}):
\begin{itemize}
	\item A vector $x\in X$ is nonnegative, $x\geq0$, if $x\in K$, and positive, $x>0$, if $x\in K\setminus\{0\}$.
	\item An operator $L\in\L(X)$ is nonnegative if $Lx\in K$ for every $x\in K$.
	\item The cone is reproducing if $K-K=X$.
	\item The dual cone is
	$$K'=\big\{x'\in X':\ \langle x',x\rangle\geq0,\ \forall\, x\in K\big\}.$$
\end{itemize}

We are interested in the existence of nonzero eigenvectors associated with the first eigenvalue of an operator of the form $A-T$, where $A:D(A)\subset X\to X$ is a closed, densely defined operator and $T\in\L(X)$ is nonnegative and compact. The ideas are based on those of the proof of the Krein--Rutman theorem in \cite{deimling}. We first present two preliminary results.

\begin{lemma}\label{Lemlpvs1}
	Let $A:D(A)\subset X\to X$ be a closed and densely defined operator, and $T\in\L(X)$, such that $0\notin\si(A)$, $A^{-1}$ and $A^{-1}T$ are nonnegative, and $\rho(A^{-1}T)<1$. Then $A-T$ is invertible with nonnegative inverse.
\end{lemma}
\begin{proof}
	It suffices to use that $\rho(A^{-1}T)<1$ implies that $I-A^{-1}T$ is invertible, with
	$$\big(I-A^{-1}T\big)^{-1}=\sum_{n=0}^\infty\big(A^{-1}T\big)^n.$$
	Using then that
	$$(A-T)^{-1}=\big(I-A^{-1}T\big)^{-1}A^{-1}=\sum_{n=0}^\infty\big(A^{-1}T\big)^nA^{-1},$$
	where all the terms of the series are nonnegative, the result follows.
\end{proof}

\begin{definition}\label{defilap}
	Let $L:D(L)\subset X\to X$ be a closed, densely defined operator such that, for some $\be\geq0$, $0\notin\si(L+\be I)$ and $(L+\be I)^{-1}\geq0$. The principal (or first) spectral value of $L$ is
	\beq\label{deflap}
	\la_p(L):=\frac{1}{\rho\big((L+\be I)^{-1}\big)}-\be.
	\eeq
\end{definition}

\begin{remark}\label{remlapgen}
	Definition \ref{defilap} does not depend on $\be$. Indeed, since $(L+\be I)^{-1}>0$, its spectral radius belongs to its spectrum \cite[Proposition V.4.1]{Schaefer}. Hence,
	$$\la_p(L)\in\si(L)\qquad\hbox{and}\qquad|z+\be|\geq\la_p(L)+\be\quad\forall\,z\in\si(L),$$
	so no real number in $(-\be,\la_p(L))$ lies in $\si(L)$. As $L-sI$ is also invertible for $s\leq-\be$, we conclude that
	$$\la_p(L)=\min\big\{\si(L)\cap\RR\big\}.$$
\end{remark}

Since $\la_p(L+\be I)=\la_p(L)+\be$ and adding $\be I$ to $L$ only translates its spectrum, without changing its eigenvectors, from now on we assume, without loss of generality, that $\be=0$, that is,
$$0\notin\si(L)\qquad\hbox{and}\qquad L^{-1}\geq0.$$
Then $\la_p(L)=1/\rho(L^{-1})>0$ is the minimal modulus of the spectral values of $L$, since $\si(L^{-1})\setminus\{0\}=\{1/z:\ z\in\si(L)\}$. Moreover, for $|\la|<\la_p(L)$,
\beq\label{serieres}
(L-\la I)^{-1}=\sum_{n=0}^\infty L^{-(n+1)}\la^n.
\eeq

\begin{lemma}\label{Lemlpvs2}
	Let $K$ be a reproducing cone. Assume that $L:D(L)\subset X\to X$ is closed and densely defined, with $0\notin\si(L)$, $L^{-1}$ nonnegative and such that
	$$\si(L)\cap\big\{\la\in\CC:\ |\la|=\la_p(L)\big\}$$
	consists of eigenvalues. Then $\la_p(L)$ is an eigenvalue.
\end{lemma}
\begin{proof}
	We take
	$$\hat X=\big\{u+iv:\ u,v\in X\big\},$$
	and extend $L$ to $\hat X$ by $L(u+iv)=Lu+iLv$.

	We argue by contradiction. If $\la_p(L)$ is not a spectral value, then the function $\la\mapsto(L-\la I)^{-1}$, which is defined at least in the ball of centre zero and radius $\la_p(L)$, also exists in a neighbourhood of $\la_p(L)$ and is analytic in this neighbourhood. Therefore, for every $x_0\in K$, $x_0'\in K'$, the function
	$$\ph(\la)=\big\langle x_0',(L-\la I)^{-1}x_0\big\rangle,\qquad|\la|<\la_p(L),$$
	can be extended analytically to that neighbourhood. In this equality, for a vector $w=u+iv$, $\langle x_0',w\rangle$ must be understood as $\langle x_0',u\rangle+i\langle x_0',v\rangle$.

	Using \eqref{serieres}, we have
	$$\ph(\la)=\sum_{n=0}^\infty\big\langle x_0',L^{-(n+1)}x_0\big\rangle\la^n,$$
	where the coefficients are nonnegative. Pringsheim's theorem \cite{deimling} then proves that the radius of convergence of this series is greater than $\la_p(L)$. By linearity, and taking into account that the cone is reproducing, the result is also true if $x_0\in\hat X$.

	Let now $\la_0\in\si(L)$ with $|\la_0|=\la_p(L)$, and let $x_0$ be an associated eigenvector of norm one. Writing $\la_0=a_0+ib_0$ and $x_0=u_0+iv_0$, we have
	$$Lu_0=a_0u_0-b_0v_0,\qquad Lv_0=b_0u_0+a_0v_0.$$
	If $u_0=0$, then $b_0=0$ and $Lv_0=a_0v_0$, in which case, replacing $x_0$ by $v_0$, we can assume $u_0\neq0$.

	Changing the sign of $u_0$ if necessary, we can also assume that $u_0\notin K$. Hence, by the second geometric form of the Hahn--Banach theorem, there exists $x_0'\in K'$ such that
	$$\langle x_0',u_0\rangle<0.$$

	Taking this pair $x_0'$, $x_0$, and using that
	$$(L-\la I)^{-1}x_0=\frac{x_0}{\la_0-\la},\qquad\forall\,\la\in\CC,\ |\la|<\la_p(L),$$
	we obtain that the function
	$$\la\mapsto\ph(\la)=\frac{\langle x_0',x_0\rangle}{\la_0-\la}=\frac{\langle x_0',u_0\rangle+i\langle x_0',v_0\rangle}{\la_0-\la},$$
	defined for $|\la|<\la_p(L)$, can be extended analytically to a neighbourhood of $\la_0$.

	If $a_0\neq0$, we can take $\la=a+ib_0$, and we obtain that there exists
	$$\lim_{a\to a_0,\ |a|<|a_0|}\frac{\langle x_0',u_0\rangle+i\langle x_0',v_0\rangle}{a_0-a},$$
	which leads to a contradiction, since the real part tends to infinity.

	Analogously, in the case $\la_0=ib_0$, we can take $\la=bi$ with $|b|<|b_0|$ to deduce that there exists
	$$\lim_{b\to b_0,\ |b|<|b_0|}\frac{\langle x_0',v_0\rangle-i\langle x_0',u_0\rangle}{b_0-b},$$
	which also leads to a contradiction.
\end{proof}

Using the previous results, we can now prove the following theorem on the existence of positive eigenvectors.

\begin{theorem}\label{exiAupo}
	Let $K\subset X$ be a reproducing cone, $A:D(A)\subset X\to X$ a closed, densely defined linear operator and $T\in\L(X)$ a nonnegative compact operator such that, defining $L=A-T$,
	\beq\label{hipoA}
	0\notin\si(L),\qquad L^{-1}\ \hbox{ is nonnegative},
	\eeq
	\beq\label{hipoA1}
	\si(A)\cap\big\{\la\in\CC:\ |\la|=\la_p(L)\big\}=\emptyset,
	\eeq
	\beq\label{hipoA2}
	\exists\,\al>\la_p(L)\ \hbox{ such that }\ \al I\leq A\quad(\hbox{i.e. }\al u\leq Au,\ \forall\,u\in D(A)\cap K),
	\eeq
	\beq\label{hipoA3}
	\big(A-\la_p(L)I\big)^{-1}\geq0.
	\eeq
	Then $\la_p(L)$ is an eigenvalue of $L$ with finite algebraic multiplicity, which has positive eigenvectors. Moreover, denoting
	\beq\label{defE}
	E=I-\big(A-\la_p(L)I\big)^{-1}T,
	\eeq
	there exists $m\geq1$ such that
	\beq\label{ConJor}
	\begin{aligned}
		&\Ker(E)\subsetneq\Ker(E^2)\subsetneq\cdots\subsetneq\Ker(E^m)=\Ker(E^{m+1})=\cdots,\\
		&\Ran(E)\supsetneq\Ran(E^2)\supsetneq\cdots\supsetneq\Ran(E^m)=\Ran(E^{m+1})=\cdots,\\
		&X=\Ker(E^m)\oplus\Ran(E^m).
	\end{aligned}
	\eeq
	Furthermore, setting $E^0=I$ and
	$$d_l:=\dim\Ker(E^l)-\dim\Ker(E^{l-1})=\dim\big(\Ran(E^{l-1})/\Ran(E^l)\big),\qquad l\geq1,$$
	the sequence $(d_l)_{l\geq1}$ is nonincreasing, with $d_l\geq1$ for $1\leq l\leq m$ and $d_l=0$ for $l>m$, and the subspace $E^{m-1}\big(\Ker(E^m)\big)\subset\Ker(E)$, which has dimension $d_m$, admits a basis of positive eigenvectors of $L$. In particular, $L$ has at least $d_m$ linearly independent positive eigenvectors.
\end{theorem}

\begin{proof}
	We write $\la_p:=\la_p(L)$.

	For every $\la\in\CC$ with $|\la|=\la_p$ and every $v\in X$, the equation
	$$Lu-\la u=v$$
	is equivalent to
	$$u-(A-\la I)^{-1}Tu=(A-\la I)^{-1}v,$$
	where the operator $(A-\la I)^{-1}T$ is compact. Thanks to Fredholm's theorem, every $\la\in\si(L)$ with $|\la|=\la_p$ is an eigenvalue of $L$. By Lemma \ref{Lemlpvs2}, $\la_p$ is an eigenvalue of $L$.

	We are going to prove that, for every $\la>0$,
	\beq\label{opAunn}
	P_\la^{-1}:=\big((1+\la)(A-\la_pI)-T\big)^{-1}
	\eeq
	exists and is nonnegative. Since the problem is linear, this can be done by a comparison argument, based on the positivity of $(L-\ga I)^{-1}$ for $0\leq\ga<\la_p$ given by \eqref{serieres}. To this end, we first show that the compact and nonnegative operator
	$$Q:=(A-\la_pI)^{-1}T$$
	satisfies $\rho(Q)\leq1$.

	We argue by contradiction, and assume $r:=\rho(Q)>1$. Since the cone is reproducing, it is total, and the Krein--Rutman theorem for compact operators \cite[Theorem 19.2]{deimling} provides $v>0$ such that $Qv=rv$, that is, $v\in D(A)$ and
	$$Tv=r(A-\la_pI)v.$$
	Hence
	$$Lv=Av-Tv=\la_pv-(r-1)(A-\la_pI)v.$$
	Since $\al I\leq A$ and $r>1$, we have $(r-1)(A-\la_pI)v\geq(r-1)(\al-\la_p)v$, and therefore
	$$Lv\leq\ga v,\qquad\ga:=\la_p-(r-1)(\al-\la_p)<\la_p.$$
	Since $v\geq0$, we also have $Lv\leq\ga'v$ with $\ga':=\max\{\ga,0\}\in[0,\la_p)$. Setting $w:=\ga'v-Lv\geq0$, we have $(L-\ga'I)v=-w$ and, by comparison (that is, by the positivity of $(L-\ga'I)^{-1}$ given by \eqref{serieres}),
	$$v=-(L-\ga'I)^{-1}w\leq0.$$
	Together with $v\geq0$, this gives $v=0$, a contradiction. Hence $\rho(Q)\leq1$.

	Let now $\la>0$. We apply Lemma \ref{Lemlpvs1}, with $A$ replaced by $(1+\la)(A-\la_pI)$ and $T$ unchanged:
	\begin{itemize}
		\item $(1+\la)(A-\la_pI)$ is invertible, since $\la_p\notin\si(A)$ by \eqref{hipoA1}, and its inverse $(1+\la)^{-1}(A-\la_pI)^{-1}$ is nonnegative by \eqref{hipoA3};
		\item $(1+\la)^{-1}(A-\la_pI)^{-1}T=(1+\la)^{-1}Q$ is nonnegative, and $\rho\big((1+\la)^{-1}Q\big)\leq(1+\la)^{-1}<1$.
	\end{itemize}
	Therefore $P_\la$ is invertible and $P_\la^{-1}$ is a nonnegative operator. 

	To see that there exist positive eigenvectors, we now consider the eigenvalue problem
	\beq\label{nupbau}
	(A-\la_pI)u-Tu=-\la(A-\la_pI)u,
	\eeq
	which, for $\la=0$, corresponds to the problem we are interested in,
	$$(A-T)u=\la_pu.$$
	Since \eqref{nupbau} is equivalent to
	$$\big(I-(A-\la_pI)^{-1}T\big)u=-\la u,$$
	where $(A-\la_pI)^{-1}T$ is compact, $\la=0$ is an isolated eigenvalue of \eqref{nupbau} with finite algebraic multiplicity, and therefore a pole of the resolvent. This implies the existence of operators $S_k$, $k\geq-m$, $m\geq1$, such that
	\beq\label{Laurent}
	P_\la^{-1}=\sum_{k=-m}^\infty S_k\la^k,\qquad\la\in B(0,\de)\setminus\{0\},
	\eeq
	with $\de>0$.

	We recall that the structure of this series comes from the theory of Jordan canonical forms. Namely, since $E$ given by \eqref{defE} is a compact perturbation of the identity, \eqref{ConJor} and the properties of $d_l$ follow from the Riesz--Schauder theory (see, e.g., \cite{deimling}). Moreover, defining $R_k$ by $S_k=R_k(A-\la_pI)^{-1}$, so that
	$$\Big((1+\la)I-(A-\la_pI)^{-1}T\Big)^{-1}=\sum_{k=-m}^\infty R_k\la^k,$$
	we have
	$$\Ran(R_{-m})\subset\Ker(E),\qquad\Ker(R_{-m})=\Ker(E^{m-1})\oplus\Ran(E^m),$$
	and, more generally,
	$$\Ran(R_{-m+j})\subset\Ker(E^{1+j}),\qquad0\leq j\leq m-1.$$

	Let now $z\in K$ be such that $S_{-m}z\neq0$. Thanks to \eqref{opAunn}, for $\la>0$ small enough, we have
	$$\sum_{k=-m}^\infty\la^{k+m}S_kz=\la^mP_\la^{-1}z\geq0.$$
	Taking the limit as $\la\to0^+$, we then have $S_{-m}z>0$ which, together with $\Ran(S_{-m})\subset\Ker(E)$, implies the existence of a nonzero eigenvector $u:=S_{-m}z\geq0$ of $A-T$ associated with $\la_p$.

	In fact, there exists a basis of $\Ran(S_{-m})$ formed by nonnegative eigenvectors of $A-T$ associated with $\la_p$, which can be proved by induction on the number of elements of the basis. We have already seen how to construct a nonzero element. Assume that we have constructed $j$ linearly independent eigenvectors $u_1,\dots,u_j$, with $j<\dim\Ran(S_{-m})$. We argue by contradiction. If the result is not true for $j+1$, then
	$$S_{-m}z\in{\rm Lin}(u_1,\dots,u_j),\qquad\forall\,z\in K.$$
	On the other hand, there exists $w\in X$ such that $S_{-m}w$ is linearly independent of $u_1,\dots,u_j$, which, using the decomposition $w=w^+-w^-$ with $w^-,w^+\in K$, leads to a contradiction.
\end{proof}

\begin{remark}\label{remHilbert}
	If $X$ is a Hilbert space and $A-T$ is symmetric, then $m=1$ in Theorem \ref{exiAupo}, and there exists a basis of $\Ker(L-\la_pI)$ formed by positive eigenvectors.
\end{remark}

For non-symmetric operators, $m\geq2$ may occur (Example \ref{exred}). In Section \ref{sec:mp} we show that this, as well as the existence of several independent nonnegative eigenvectors, is ruled out when the kernel is irreducible.

\section{Nonlocal operators on measure spaces}\label{sec:nonlocal}

In this section we apply the abstract results of Section \ref{sec:abstract} to the nonlocal operator \eqref{eqL}. Let $(\Om,\M,\mu)$ be a measure space with $\mu(\Om)<+\infty$, $a\in L^\infty_\mu(\Om)$ and $k\in L^\infty_{\mu\otimes\mu}(\Om\times\Om)$, $k\geq0$. We define $L:L^2_\mu(\Om)\to L^2_\mu(\Om)$ by
$$Lu=au-\into k(x,y)u(y)\,d\mu(y),\qquad\forall\,u\in L^2_\mu(\Om).$$
It is simple to see that $L$ is continuous. We also consider $A,T:L^2_\mu(\Om)\to L^2_\mu(\Om)$ given by
\beq\label{defAT}
Au=au,\qquad Tu=\into k(x,y)u(y)\,d\mu(y),\qquad\forall\,u\in L^2_\mu(\Om).
\eeq
With this definition, clearly, $L=A-T$.

Since $T$ is bounded, by Lemma \ref{Lemlpvs1} the operator $L+\be I$ is invertible with nonnegative inverse for every constant $\be$ large enough, so $\la_p(L)$ is given by Definition \ref{defilap}. As in Section \ref{sec:abstract}, we assume from now on, without loss of generality, that $\be=0$, that is,
\beq\label{coerL}
0\notin\si(L)\qquad\hbox{and}\qquad L^{-1}\geq0,
\eeq
so that $\la_p(L)=1/\rho(L^{-1})>0$.

We first show that the principal spectral value never exceeds the essential infimum of $a$ and that, when it lies strictly below it, it is an eigenvalue with nonnegative eigenfunctions; we also obtain the weak maximum principle (Theorem \ref{lemdicot}). Then we extend to our framework two well-known properties of the principal eigenvalue, previously established for continuous kernels in $\RR^N$: its Lipschitz dependence on the potential (Proposition \ref{corplip}) and its monotonicity with respect to the domain (Proposition \ref{Cordome}).

We now obtain some properties of the spectrum of $L$. We start by recalling the following results, which are proved as in the symmetric case in Theorems 3.1 and 3.2 of \cite{CMS1}.

\begin{proposition}\label{prok0}
	If $k$ is the null function, then the essential range $R_a$ of $a$ is equal to the spectrum of $L$. Moreover, for every $\la\in R_a$:
	\begin{itemize}
		\item If $\mu\big(a^{-1}(\{\la\})\big)>0$, then $\la$ is an eigenvalue of $L$, whose eigenfunctions are the functions $u\in L^2_\mu(\Om)$ such that $u=0$ a.e. in $a^{-1}(\RR\setminus\{\la\})$.
		\item Otherwise, $\la$ belongs to the continuous spectrum of $L$.
	\end{itemize}
\end{proposition}

\begin{proposition}\label{RacSp}
	$R_a$ is contained in the spectrum of $L$. The other elements of the spectrum of $L$ are eigenvalues associated with a space of finite dimension, which coincides with the codimension.
\end{proposition}

As a consequence of the previous results, we prove:

\begin{theorem}\label{lemdicot}
	$\la_p(L)$ is a spectral value of $L$ and it satisfies
	\beq\label{desigdic}
	\la_p(L)\leq\essinf_\Om a.
	\eeq
	If $\la<\la_p(L)$, then $\la$ is in the resolvent set of $L$, and the weak maximum principle holds:
	\beq\label{ppmd}
	Lu-\la u\geq0\ \hbox{ in }\Om\ \Longrightarrow\ u\geq0\ \hbox{ in }\Om.
	\eeq
	If inequality \eqref{desigdic} is strict, then $\la_p(L)$ is an eigenvalue of $L$ with a positive eigenfunction.
\end{theorem}
\begin{proof}
	By Proposition \ref{RacSp}, we know that $\essinf_\Om a$ is a spectral value of $L$, so that 
	$$\rho(L^{-1})\geq\Big(\essinf_\Om a\Big)^{-1}.$$
	This proves inequality \eqref{desigdic}, and that, in case of equality, $\la_p(L)$ is a spectral value of $L$.

	Assume now that inequality \eqref{desigdic} is strict. We know that there exists $\la\in\CC$ with $|\la|=\la_p(L)$ which is a spectral value of $L$. By Proposition \ref{RacSp}, such a spectral value is an eigenvalue of $L$. Let us then consider an associated eigenfunction $u$ of norm one. Taking the modulus in the equality
	$$au=\la u+\into k(x,y)u(y)\,d\mu(y),$$
	we have
	$$a|u|\leq\la_p(L)|u|+\into k(x,y)|u(y)|\,d\mu(y)\qquad\hbox{a.e. in }\Om,$$
	or, equivalently,
	\beq\label{DesintP}
	L|u|\leq\la_p(L)|u|\qquad\hbox{a.e. in }\Om.
	\eeq

	We also know that, for every $\la$ with $0<\la<\la_p(L)$,
	$$(L-\la I)^{-1}=\sum_{j\geq1}\big(L^{-1}\big)^j\la^{j-1},$$
	and in particular $(L-\la I)^{-1}$ is nonnegative (for $\la\leq0$, it suffices to write $(L-\la I)^{-1}=\sum_{n\geq0}(\be+\la)^n(L+\be I)^{-n-1}$, with $\be>-\la$ as in Definition \ref{defilap}, where $(\be+\la)\rho\big((L+\be I)^{-1}\big)=(\be+\la)/(\be+\la_p(L))<1$), which proves the weak maximum principle. 

	From now on, assume that inequality \eqref{desigdic} is strict. It suffices to show that we are in the conditions of Theorem \ref{exiAupo}, with $A$ and $T$ given by \eqref{defAT}.

	First, since \eqref{desigdic} is strict, we have $\la_p(L)I<A$, which implies that there exists $\al>\la_p(L)$ such that
	$$\la_p(L)I<\al I\leq A,$$
	so \eqref{hipoA2} holds. Moreover, $(A-\la_p(L)I)^{-1}$ is the multiplication by $(a-\la_p(L))^{-1}\geq0$, so \eqref{hipoA3} also holds.

	On the other hand, by Proposition \ref{prok0},
	$$\si(A)=R_a.$$
	Moreover, since $0<\la_p(L)<\essinf_\Om a$, we have
	$$\si(A)\cap\big\{\la\in\CC:\ |\la|=\la_p(L)\big\}=R_a\cap\{\la_p(L)\}=\emptyset,$$
	since $\la_p(L)\notin R_a$. This proves \eqref{hipoA1}.

	Finally, \eqref{hipoA} is our assumption \eqref{coerL}, and $T$ is nonnegative and compact, since $k\geq0$ and $k\in L^\infty_{\mu\otimes\mu}(\Om\times\Om)\subset L^2_{\mu\otimes\mu}(\Om\times\Om)$. Therefore, we can apply Theorem \ref{exiAupo}, which concludes the proof.
\end{proof}

The strict inequality in \eqref{desigdic} cannot be dropped. When $\la_p(L)=\essinf_\Om a$, the principal spectral value need not have an eigenfunction in $L^2_\mu(\Om)$. Coville \cite{Coville2013} showed, for continuous kernels on bounded domains of $\RR^N$ with the Lebesgue measure, that in this case there may be no eigenfunction in $L^1$, and that the role of the principal eigenfunction is then played by a positive measure, which may have a singular part (for instance, a Dirac mass) supported on the set where $a$ attains its minimum.

\begin{lemma}\label{compau}
	Let $u\geq0$ in $\Om$, $u$ not identically zero, such that there exists $\ga\in\RR$ satisfying $Lu\leq\ga u$. Then $\ga\geq\la_p(L)$.
\end{lemma}
\begin{proof}
	Let us reason by contradiction, and assume $\ga<\la_p(L)$. Then $\la_p(L-\ga I)=\la_p(L)-\ga>0$, so, by Theorem \ref{lemdicot}, $L-\ga I$ satisfies the weak maximum principle. Setting $v=\ga u-Lu$, we have $v\geq0$ and
	$$(L-\ga I)(-u)=v\geq0,$$
	which leads to $-u\geq0$, that is, $u\leq0$ a.e. in $\Om$. Together with $u\geq0$ a.e. in $\Om$, this leads to the contradiction $u=0$ a.e. in $\Om$.
\end{proof}

\begin{remark}\label{remLp}
	For simplicity, in this paper we have assumed that $\mu(\Om)<+\infty$ and $k\in L^\infty_{\mu\otimes\mu}(\Om\times\Om)$, and we have worked in $L^2_\mu(\Om)$. In general, to look for $u\in L^p_\mu(\Om)$, $1<p<\infty$, it suffices to assume
	$$k\in L^p_\mu\big(\Om;L^{p'}_\mu(\Om)\big),\qquad k(\cdot,x)\in L^1_\mu(\Om)\ \hbox{ a.e. }x\in\Om,$$
	where $p'$ is the conjugate exponent of $p$. The first condition ensures that the integral operator is well defined and compact in $L^p_\mu(\Om)$, and the second one that $\hat k$ in \eqref{defa} is well defined.
\end{remark}

We finally extend to our framework two well-known properties of the principal eigenvalue, established for continuous kernels in $\RR^N$ in \cite[Proposition 2.3]{bercovo} and \cite[Proposition 2.1]{unbounded}.

\begin{proposition}\label{corplip}
	Given $a_1,a_2\in L^\infty_\mu(\Om)$, let us consider the operators
	$$L_iw=a_iw-\into k(x,y)w(y)\,d\mu(y),\qquad i=1,2.$$
	Then
	\beq\label{lipra}
	\big|\la_p(L_2)-\la_p(L_1)\big|\leq\|a_2-a_1\|_{L^\infty_\mu(\Om)}.
	\eeq
\end{proposition}

\begin{proof}
	We first show that
	\beq\label{lipra1}
	\la_p(L_2)\leq\la_p(L_1)+\|a_1-a_2\|_{L^\infty_\mu(\Om)}.
	\eeq
	We distinguish two cases.

	\emph{Case 1: $L_1$ admits a nonnegative eigenfunction $u_1$ associated with $\la_p(L_1)$.} Then, since $u_1\geq0$,
$$
		L_2u_1=(a_2-a_1)u_1+\la_p(L_1)u_1
		\leq\Big(\|a_1-a_2\|_{L^\infty_\mu(\Om)}+\la_p(L_1)\Big)u_1,
$$
	and Lemma \ref{compau} yields \eqref{lipra1}.

	\emph{Case 2: $L_1$ admits no such eigenfunction.} Then inequality \eqref{desigdic} must be an equality for $L_1$: otherwise, by Theorem \ref{lemdicot}, $\la_p(L_1)$ would be an eigenvalue of $L_1$ with a positive eigenfunction. Hence $\la_p(L_1)=\essinf_\Om a_1$ and, applying \eqref{desigdic} to $L_2$,
$$
		\la_p(L_2)\leq\essinf_\Om a_2\leq\essinf_\Om a_1+\|a_1-a_2\|_{L^\infty_\mu(\Om)}=\la_p(L_1)+\|a_1-a_2\|_{L^\infty_\mu(\Om)}.
$$
	Interchanging the roles of $L_1$ and $L_2$, we obtain the reverse inequality, which proves \eqref{lipra}.
\end{proof}

\begin{proposition}\label{Cordome}
	Let $\om\subset\Om$ be a measurable subset with $\mu(\om)>0$. Denoting by $L_\om$ the localized operator
	$$v\in L^2_\mu(\om)\mapsto av-\int_\om k(x,y)v(y)\,d\mu(y)\in L^2_\mu(\om),$$
	we have
	$$\la_p(L)\leq\la_p(L_\om).$$
\end{proposition}
\begin{proof}
	If $\la_p(L_\om)=\essinf_\om a$, then, by Theorem \ref{lemdicot},
	$$\la_p(L)\leq\essinf_\Om a\leq\essinf_\om a=\la_p(L_\om).$$

	If $\la_p(L_\om)<\essinf_\om a$, then, by Theorem \ref{lemdicot}, there exists a nonnegative and nonzero $u\in L^2_\mu(\om)$ such that
	$$au-\int_\om k(x,y)u(y)\,d\mu(y)=\la_p(L_\om)u\quad\hbox{ in }\om.$$
	Taking $\hat u$ as the extension of $u$ by zero to $\Om$, we then have
	$$L\hat u=\la_p(L_\om)\hat u\quad\hbox{ a.e. in }\om,$$
	$$L\hat u=-\int_\om k(x,y)\hat u(y)\,d\mu(y)\leq\la_p(L_\om)\hat u\quad\hbox{ a.e. in }\Om\setminus\om,$$
	whereby Lemma \ref{compau} leads to the result.
\end{proof}

The nonnegative eigenfunctions given by Theorem \ref{lemdicot} may vanish on a set of positive measure, and they need not be unique up to multiplication by constants. Both issues are governed by the strong maximum principle, which we study in the next section.

\section{Maximum principles}\label{sec:mp}

This section is devoted to the strong maximum principle, which is the key to the positivity of solutions of nonlinear problems $Lu=F(x,u)$ and, from the biological point of view, to the persistence of the population in the whole habitat. The weak maximum principle of Theorem \ref{lemdicot} ensures that solutions are nonnegative. However, a nonnegative nontrivial solution may vanish in some regions of the habitat or not. The strong maximum principle precisely allows us to ensure that it is strictly positive, that is, that a population present in some region spreads to the whole habitat. It also ensures the positivity of the principal eigenfunction, used to build subsolutions, and it improves the spectral results of Sections \ref{sec:abstract} and \ref{sec:nonlocal}, whose nonnegative eigenfunctions may vanish on a set of positive measure or be several (Corollary \ref{corautof}). Therefore, our main result, Theorem \ref{Teocar}, is precisely a characterization of the strong maximum principle in terms of the kernel only, without the positivity of the kernel near the diagonal \eqref{condball} assumed in the literature. Recall that $\la_p(L)>0$, so that $L$ is invertible and \eqref{ppmd} holds with $\la=0$.

\begin{definition}\label{defSMP}
	As usual, we say that $L$ satisfies the \textbf{strong maximum principle} if
	\beq\label{ppomf}
	Lu\geq0\ \hbox{ a.e. in }\Om\ \Longrightarrow\ u=0\ \hbox{ a.e. in }\Om\ \hbox{ or }\ u>0\ \hbox{ a.e. in }\Om.
	\eeq
\end{definition}

We are going to obtain a characterization on $k$ for the strong maximum principle to hold. We will use the following lemma, which is interesting in itself.

\begin{lemma}\label{lemsop}
	Let
	\beq\label{Eclosed}
	E\in\M,\qquad\mu(E)>0,\qquad E\supset\Big\{x\in\Om:\ \int_Ek(x,y)\,d\mu(y)>0\Big\}.
	\eeq
	Then
	\beq\label{prCEm}
	f\in L^2_\mu(\Om),\ f=0\ \hbox{ a.e. in }\Om\setminus E,\ Lu=f\ \Longrightarrow\ u=0\ \hbox{ a.e. in }\Om\setminus E.
	\eeq
\end{lemma}
\begin{proof}
	Let $(f,u)$ be as in the left-hand side of \eqref{prCEm}. Taking into account that
	\beq\label{kcero}
	k(x,y)=0\qquad\hbox{for a.e. }(x,y)\in(\Om\setminus E)\times E,
	\eeq
	we have
	\begin{align*}
		a(x)u(x)&=f(x)+\into k(x,y)u(y)\,d\mu(y)\\
		&=\int_{\Om\setminus E}k(x,y)u(y)\,d\mu(y)\qquad\hbox{a.e. }x\in\Om\setminus E,
	\end{align*}
	which implies that the restriction of $u$ to $\Om\setminus E$ satisfies (if $\mu(\Om\setminus E)>0$)
	$$L_{\Om\setminus E}\,u=0\qquad\hbox{in }\Om\setminus E.$$
	By Proposition \ref{Cordome}, $\la_p(L_{\Om\setminus E})\geq\la_p(L)>0$, so $L_{\Om\setminus E}$ is invertible, and $u=0$ a.e. in $\Om\setminus E$.
\end{proof}

\begin{theorem}\label{Teocar}
	The following assertions are equivalent:
	\begin{enumerate}[label=(\roman*)]
		\item The kernel $k$ satisfies
		\beq\label{proK}
		E\in\M,\ \mu(E)>0,\ E\supset\Big\{x\in\Om:\ \int_Ek(x,y)\,d\mu(y)>0\Big\}\ \Longrightarrow\ \mu(\Om\setminus E)=0.
		\eeq
		\item $L$ satisfies the strong maximum principle \eqref{ppomf}.
	\end{enumerate}
\end{theorem}
\begin{proof}
	We are going to prove that \eqref{proK} implies \eqref{ppomf}. To this end, let us consider $u$ such that $Lu\geq0$ a.e. in $\Om$ and $\mu(\{u=0\})>0$. By the weak maximum principle, $u\geq0$; we have to show that $u\equiv0$. Assume by contradiction that $u\not\equiv0$, so that $Lu\not\equiv0$. We then define by induction the sets $E_n$ as follows:
	$$E_0=\big\{x\in\Om:\ Lu(x)>0\big\},$$
	$$E_{n+1}=E_n\cup\Big\{x\in\Om:\ \int_{E_n}k(x,y)\,d\mu(y)>0\Big\},\qquad\forall\,n\geq0.$$

	Clearly, $(E_n)$ is an increasing family of sets and, by construction,
	$$E=\bigcup_{n\in\NN}E_n$$
	satisfies the property in the left-hand side of \eqref{proK}. Therefore, $E$ coincides with $\Om$ up to a null set.

	To prove the result, it then suffices to show that $u>0$ a.e. in $E_n$ for every $n\in\NN$, which we can prove by induction. This contradicts $\mu(\{u=0\})>0$.

	By definition, since $au\geq Lu$, $u>0$ a.e. in $E_0$.

	Assume that $u>0$ a.e. in $E_n$ for some $n\in\NN$. Then, using
	$$a(x)u(x)\geq\into k(x,y)u(y)\,d\mu(y)\geq\int_{E_n}k(x,y)u(y)\,d\mu(y),$$
	we deduce $u>0$ a.e. in $E_{n+1}$.

	The converse is an immediate consequence of Lemma \ref{lemsop}. Indeed, if $E$ is as in the left-hand side of \eqref{proK} and $u=L^{-1}\chi_E$, then:
	\begin{itemize}
		\item $u>0$ a.e. in $\Om$, by the strong maximum principle;
		\item $u=0$ a.e. in $\Om\setminus E$, by Lemma \ref{lemsop}.
	\end{itemize}
	Hence $\mu(\Om\setminus E)=0$.
\end{proof}

Theorem \ref{Teocar} is the main result of this paper. We say that $k$ is \emph{irreducible} if \eqref{proK} holds; by \eqref{kcero}, this means that there is no region $E$ of the habitat, with $\mu(E)>0$ and $\mu(\Om\setminus E)>0$, that individuals cannot leave.

\begin{remark}\label{remsell}
	Let us stress the main features of this characterization.
	\begin{enumerate}[label=(\roman*)]
		\item Irreducibility is necessary and sufficient for the strong maximum principle: the strong maximum principle holds if and only if the kernel connects the whole habitat. In the language of positive operators, \eqref{proK} is the irreducibility of $T$ \cite[Definition III.8.1]{Schaefer}.
		\item It does not require the positivity of the kernel near the diagonal. In the literature, for $\Om\subset\RR^N$ open and $k$ continuous, the strong maximum principle is obtained under the sufficient condition \eqref{condball} \cite{Coville2013, Coville2010, bercovo, LiCovilleWang2017}, which implies $k(x,x)>0$. As we showed in \cite{CMS1} for symmetric kernels, this assumption is not intrinsic to the strong maximum principle, and Theorem \ref{Teocar} shows the same for general kernels: every kernel satisfying \eqref{condball} in those works is irreducible, while $k(x,y)=xy$ and $k(x,y)=|x-y|$ on $[0,1]$ are irreducible (Examples \ref{remcontra} and \ref{exabs}) but vanish on the diagonal, so \eqref{condball} fails.
		\item It requires no metric nor continuity, so it applies in the same way to networks of patches, where it is the irreducibility of the matrix $(k(x_i,x_j))$, and to habitats formed by regions of different dimension.
	\end{enumerate}
\end{remark}

As announced, the strong maximum principle improves Theorems \ref{exiAupo} and \ref{lemdicot}: the $d_m\geq1$ linearly independent nonnegative eigenfunctions, which may vanish on a set of positive measure, and the index $m\geq1$ reduce, under irreducibility, to the simplest case, as in the classical Krein--Rutman and Perron--Frobenius theorems.

\begin{corollary}\label{corautof}
	Assume that $k$ is irreducible and $\la_p:=\la_p(L)<\essinf_\Om a$. Then:
	\begin{itemize}
		\item $\la_p$ is the only eigenvalue of $L$ with modulus $\la_p$;
		\item $m=1$ and $\dim\Ker(L-\la_pI)=1$ in Theorem \ref{exiAupo};
		\item a basis of $\Ker(L-\la_pI)$ is formed by an eigenfunction $u>0$ a.e. in $\Om$.
	\end{itemize}
\end{corollary}
\begin{proof}
	If $u$ is an eigenfunction associated with $\la_p$, we have $u>0$ a.e. in $\Om$ by Theorem \ref{Teocar} (if $u\geq0$, $u\not\equiv0$, this follows from the induction in its proof, starting from $E_0=\{u>0\}$, since $(a-\la_p)u=Tu$ with $a-\la_p>0$; such a $u$ exists by Theorem \ref{lemdicot}). This proves the existence of an eigenfunction $u$ strictly positive in $\Om$ associated with $\la_p$.

	Since $L^*$ is in the same conditions as $L$, with kernel $k^*(x,y)=k(y,x)$, which is also irreducible, there also exists $u^*\in L^2_\mu(\Om)$ such that
	$$L^*u^*=\la_pu^*\quad\hbox{ and }\quad u^*>0\qquad\hbox{a.e. in }\Om.$$

	Let $\la\in\CC$ be an eigenvalue of $L$ with $|\la|=\la_p$ and $w$ an associated eigenfunction. Thanks to \eqref{DesintP}, we know that $\la_p|w|-L|w|\geq0$ a.e. in $\Om$, and therefore
	$$0\leq\into\big(\la_p|w|-L|w|\big)u^*\,d\mu=\into|w|\big(\la_pu^*-L^*u^*\big)\,d\mu=0.$$
	Since $u^*>0$ a.e. in $\Om$, this proves $\la_p|w|-L|w|=0$ a.e. in $\Om$, and therefore $|w|$ is also a nonnegative eigenfunction of $L$ associated with $\la_p$, so $|w|>0$ a.e. in $\Om$.

	Since \eqref{DesintP} is an equality, we must have, a.e. in $\Om$,
	$$\Big|\la w+\into k(x,y)w(y)\,d\mu(y)\Big|=\la_p|w|+\into k(x,y)|w(y)|\,d\mu(y).$$
	Since $|w|>0$, this implies that ${\rm Arg}(w)$ is constant a.e. in $\Om$ and ${\rm Arg}(w)={\rm Arg}(\la w)$. This is only possible if $\la=\la_p$ and $w$ is strictly positive or strictly negative a.e. in $\Om$, up to a constant factor.

	Taking into account that, given two eigenfunctions $u_1,u_2$ associated with $\la_p$, every combination $c_1u_1+c_2u_2$, $c_1,c_2\in\RR$, is, up to null sets, always zero, always positive or always negative, we deduce that the space of eigenfunctions has dimension one.

	Finally, let $v\in\Ker(L-\la_pI)^2$. Then $\hat v=(L-\la_pI)v\in\Ker(L-\la_pI)$, and therefore it does not change sign in $\Om$. Taking $u^*$ as before, we have
	$$\into u^*\hat v\,d\mu=\into u^*(L-\la_pI)v\,d\mu=\into(L^*-\la_pI)u^*\,v\,d\mu=0,$$
	which implies that $\hat v$ is the null function, and therefore $v\in\Ker(L-\la_pI)$. This proves $\Ker(L-\la_pI)^2=\Ker(L-\la_pI)$ and, since $E=(A-\la_pI)^{-1}(L-\la_pI)$, $m=1$.
\end{proof}

We now show that Theorem \ref{exiAupo} is optimal: without irreducibility, the principal eigenfunction may vanish on a set of positive measure and Jordan blocks may appear, that is, $m\geq2$ may occur in Theorem \ref{exiAupo}.

\begin{example}\label{exred}
	Let $\Om=\Om_1\cup\Om_2$, with $\Om_1=[0,1]$ and $\Om_2=[2,3]$, endowed with the Lebesgue measure, $a\equiv1$ and, for some constants $b,c>0$,
	$$k(x,y)=\left\{\begin{array}{ll}
		c, & (x,y)\in(\Om_1\times\Om_1)\cup(\Om_2\times\Om_2),\\[2pt]
		b, & (x,y)\in\Om_2\times\Om_1,\\[2pt]
		0, & (x,y)\in\Om_1\times\Om_2.
	\end{array}\right.$$
	Since $k(x,y)$ is the rate at which individuals move from $y$ to $x$, they move from $\Om_1$ to $\Om_2$ but not back, as along a river. In particular, $E=\Om_2$ satisfies the left-hand side of \eqref{proK} while $\mu(\Om\setminus E)>0$, so $k$ is not irreducible. In this case,
	$$L\chi_{\Om_2}=(1-c)\,\chi_{\Om_2},\qquad L\chi_{\Om_1}=(1-c)\,\chi_{\Om_1}-b\,\chi_{\Om_2},$$
	and $L$ is the identity on the functions with zero mean in $\Om_1$ and in $\Om_2$, so that $\si(L)=\{1,1-c\}$ and $\la_p(L)=1-c<1=\essinf_\Om a$. Hence $\Ker(L-\la_p(L)I)$ is spanned by $\chi_{\Om_2}$, which vanishes in $\Om_1$, and
	$$(L-\la_p(L)I)\big(-b^{-1}\chi_{\Om_1}\big)=\chi_{\Om_2},\qquad(L-\la_p(L)I)^2\big(-b^{-1}\chi_{\Om_1}\big)=0.$$
	Since $A-\la_p(L)I=cI$, we have $E=c^{-1}(L-\la_p(L)I)$ in \eqref{defE}, so a Jordan block of size two appears and $m=2$. From the biological point of view, a population initially located in $\Om_1$ feeds $\Om_2$ without receiving individuals back. This situation is impossible for symmetric operators (Remark \ref{remHilbert}).
\end{example}

We finally consider a restrictive version of the strong maximum principle, which provides uniform positive lower bounds, useful, for instance, to compare positive solutions of nonlinear problems.

\begin{definition}\label{defRSMP}
	We say that $L$ satisfies the \textbf{restrictive strong maximum principle} if
	\beq\label{ppomf2}
	u\geq0,\ u\not\equiv0,\ Lu\geq0\ \Longrightarrow\ \exists\,\de>0\ \hbox{ such that }\ u\geq\de\ \hbox{ a.e. in }\Om.
	\eeq
\end{definition}

Clearly, \eqref{ppomf2} implies \eqref{ppomf}. By abuse of language, we will also say that $k$ satisfies the restrictive strong maximum principle when every operator of the form \eqref{eqL} associated with $k$ satisfies \eqref{ppomf2}. The converse implication fails.

\begin{example}\label{remcontra}
	Let $\Om=[0,1]$, $a\equiv1$ and $k(x,y)=xy$. Then $k$ is irreducible, since
	$$\int_Ek(x,y)\,dy=x\int_Ey\,dy>0\qquad\hbox{for }x>0,\ \hbox{whenever }|E|>0.$$
	However, $u(x)=x$ satisfies $Lu=\frac23u\geq0$ and $\essinf u=0$.
\end{example}

A simple sufficient condition ensuring \eqref{ppomf2} within our abstract framework is provided by the following result.

\begin{lemma}\label{lem:smp_sufficient}
	Assume that
	\beq\label{cond}
	k(x,y)\geq\eta>0\qquad\hbox{for a.e. }(x,y)\in\Om\times\Om,
	\eeq
	for some constant $\eta>0$. Then every operator $L$ of the form \eqref{eqL} satisfies \eqref{ppomf2}.
\end{lemma}
\begin{proof}
	Let $u\geq0$ a.e. in $\Om$, with $u\not\equiv0$, such that $Lu\geq0$ a.e. in $\Om$. Since $u\not\equiv0$, we have
	\begin{align*}
		0<\eta\into u(y)\,d\mu(y)&\leq\into k(x,y)u(y)\,d\mu(y)\\
		&\leq a(x)u(x)\\
		&\leq\|a\|_{L^\infty_\mu(\Om)}\,u(x)\qquad\hbox{a.e. in }\Om.
	\end{align*}
	Hence
	$$u\geq\frac{\eta}{\|a\|_{L^\infty_\mu(\Om)}}\into u(y)\,d\mu(y)>0\qquad\hbox{a.e. in }\Om,$$
	and $L$ satisfies \eqref{ppomf2}.
\end{proof}

In the particular case where $\Om$ is a compact Hausdorff topological space and $\mu$ is a Radon measure, we can provide a less restrictive condition. For this, we introduce the following auxiliary lemma.

\begin{lemma}\label{lem:radon_density}
	Let $A\subset\Om$ be a measurable set. Then, for almost every $x\in A$,
	$$\mu(A\cap U)>0,\qquad\forall\,U\hbox{ neighbourhood of }x.$$
\end{lemma}
\begin{proof}
	Let $E$ be the set of points in $A$ that do not satisfy the statement, and consider a compact subset $K\subset E$.

	For every $x\in K$, there exists a neighbourhood $U_x$ such that $\mu(U_x\cap A)=0$. By compactness, $K\subset\bigcup_{i=1}^nU_{x_i}$ for some $x_1,\dots,x_n\in K$, which yields
	$$\mu(K)\leq\sum_{i=1}^n\mu(A\cap U_{x_i})=0.$$

	Thus $\mu(K)=0$ for every compact $K\subset E$. Since $\mu$ is a Radon measure,
	$$\mu(E)=\sup\big\{\mu(K):\ K\subset E\ \hbox{ compact}\big\}=0,$$
	which completes the proof.
\end{proof}

\begin{proposition}\label{ppmf}
	Assume that $\mu(U)>0$ for every nonempty open set $U\subset\Om$ and that (a bounded representative of) $k$ satisfies:
	\begin{itemize}
		\item \emph{Semicontinuity property:} for all $\ep>0$ and all $x_0\in\Om$, there exists a neighbourhood $\mathcal U$ of $x_0$ such that
		$$k(x,y)\geq k(x_0,y)-\ep,\qquad\forall\,x\in\mathcal U,\ \forall\,y\in\Om.$$
		Moreover, for every $x\in\Om$, the set $\{y\in\Om:\ k(x,y)>0\}$ is open.
		\item \emph{Pointwise irreducibility:} for all $x_0,x\in\Om$, there exist $x_i\in\Om$ ($1\leq i\leq n$) such that $x_n=x$ and
		$$k(x_{i+1},x_i)>0\qquad\hbox{for }0\leq i\leq n-1.$$
	\end{itemize}
	Then every operator $L$ of the form \eqref{eqL} satisfies \eqref{ppomf2}.
\end{proposition}
\begin{proof}
	Let $u\geq0$, $u\not\equiv0$, such that $Lu\geq0$ a.e. in $\Om$. We are going to prove that the function
	$$H:x\in\Om\mapsto\into k(x,y)u(y)\,d\mu(y)\in\RR$$
	is strictly positive at every point. Observe that, since $au\geq H\geq0$ and $u\geq0$,
	\beq\label{uH}
	u(x)\geq\frac{1}{\|a\|_{L^\infty_\mu(\Om)}}H(x),\qquad\hbox{a.e. }x\in\Om.
	\eeq

	Let
	$$E=\big\{x\in\Om:\ u(x)>0\big\}.$$
	We then know (see Lemma \ref{lem:radon_density}) that, for a.e. $x\in E$,
	$$\mu(E\cap U)>0,\qquad\forall\,U\hbox{ neighbourhood of }x.$$
	We fix $x_0\in E$ satisfying the above property. We set $A_0=\{x_0\}$ and, for every $n\geq1$,
	$$A_n=\big\{x\in\Om:\ \exists\,y\in A_{n-1}\hbox{ such that }k(x,y)>0\big\}.$$
	Observe that $A_n$ is open for every $n\geq1$, thanks to the semicontinuity of $k$, since, if $k(\tilde x,y)>0$ for some $(\tilde x,y)$, then $k(x,y)>0$ for $x$ in a neighbourhood of $\tilde x$.

	We will prove by induction that $H(x)>0$ for all $x\in A_n$, $n\geq1$.

	Assume $n=1$ and let $x\in A_1$. Since $k(x,x_0)>0$ and the set $\{y\in\Om:\ k(x,y)>0\}$ is open, there exists a neighbourhood $U$ of $x_0$ such that $k(x,y)>0$ for all $y\in U$. Since $\mu(U\cap E)>0$,
	$$H(x)=\into k(x,y)u(y)\,d\mu(y)\geq\int_{U\cap E}k(x,y)u(y)\,d\mu(y)>0.$$

	Assume the result holds for $A_n$, $n\geq1$, and let $x\in A_{n+1}$. Then there exists $\tilde y\in A_n$ such that $k(x,\tilde y)>0$. As before, there exists an open neighbourhood $U$ of $\tilde y$ such that $k(x,y)>0$ for all $y\in U$. Since $A_n$ is open, we can assume $U\subset A_n$, and $\mu(U)>0$ because $U$ is a nonempty open set. It then holds that
	\begin{align*}
		H(x)&=\into k(x,y)u(y)\,d\mu(y)\\
		&\geq\int_Uk(x,y)u(y)\,d\mu(y)\\
		&\geq\frac{1}{\|a\|_{L^\infty_\mu(\Om)}}\int_Uk(x,y)H(y)\,d\mu(y)>0.
	\end{align*}

	We have therefore proved that $H$ is positive on the union of the sets $A_n$, but, by the irreducibility hypothesis on $k$, this union is equal to $\Om$.

	Finally, by the semicontinuity property, for every $x_0\in\Om$ and $\ep>0$ we have
	$$H(x)\geq H(x_0)-\ep\|u\|_{L^1_\mu(\Om)}\qquad\forall\,x\in\mathcal U,$$
	so $H$ is lower semicontinuous. Since $\Om$ is compact, $H$ attains its minimum at some point $\hat x\in\Om$, and $H(\hat x)>0$. We then have
	$$u(x)\geq\frac{1}{\|a\|_{L^\infty_\mu(\Om)}}H(x)\geq\frac{1}{\|a\|_{L^\infty_\mu(\Om)}}H(\hat x)>0,\qquad\hbox{a.e. }x\in\Om,$$
	which proves the result.
\end{proof}

The following example is especially relevant: it shows that even the restrictive strong maximum principle holds for kernels vanishing on the whole diagonal, a situation excluded by \eqref{condball}.

\begin{example}\label{exabs}
	Let $\Om=[0,1]$, endowed with the Lebesgue measure, and $k(x,y)=|x-y|$. Then $k$ satisfies the assumptions of Proposition \ref{ppmf}. Indeed, if $|x-x_0|<\ep$, then
	$$k(x,y)=|x-y|\geq|x_0-y|-|x-x_0|\geq k(x_0,y)-\ep,\qquad\forall\,y\in\Om,$$
	the set $\{y\in\Om:\ k(x,y)>0\}=[0,1]\setminus\{x\}$ is open, and any two points $x_0,x\in\Om$ are joined in at most two steps. Hence the restrictive strong maximum principle holds, although $k$ vanishes on the diagonal and \eqref{condball} fails.
\end{example}

To conclude this section, we would like to highlight that, for non-symmetric kernels on general measure spaces, the strong maximum principle is characterized by the irreducibility of the kernel, which also yields the positivity and simplicity of the principal eigenfunction. In contrast, the restrictive strong maximum principle holds under the conditions of Lemma \ref{lem:smp_sufficient} and Proposition \ref{ppmf}.

\section*{Acknowledgements}
ACS, MMB and AS have been partially supported by Ministry of Science, Innovation and Universities of Spain under research project PID2023-149509NB-I00. AS also has been supported by University of Sevilla under grants SOL2024-31708 and SOL2024-31596. The authors thank IMUS-Mar\'ia de Maeztu grant CEX2024-001517-M - Apoyo a Unidades de Excelencia Mar\'ia de Maeztu, funded by MICIU/AEI/10.13039/501100011033.

\section*{Data availability}
No data was used for the research described in the article.



{\small\begin{thebibliography}{99}

\bibitem{AMRT2008} F. Andreu, J.M. Maz\'on, J.D. Rossi, J. Toledo, The Neumann problem for nonlocal nonlinear diffusion equations, J. Evol. Equ. 8 (2008) 189--215.

\bibitem{BaiLi2015} X. Bai, F. Li, Global dynamics of a competition model with nonlocal dispersal II: The full system, J. Differential Equations 258 (2015) 2655--2685.

\bibitem{BaoShen2017} X. Bao, W. Shen, Criteria for the existence of principal eigenvalues of time periodic cooperative linear systems with nonlocal dispersal, Proc. Amer. Math. Soc. 145 (2017) 2881--2894.

\bibitem{BatesZhao} P.W. Bates, G. Zhao, Existence, uniqueness and stability of the stationary solution to a nonlocal evolution equation arising in population dispersal, J. Math. Anal. Appl. 332 (2007) 428--440.

\bibitem{bercovo} H. Berestycki, J. Coville, H. Vo, On the definition and the properties of the principal eigenvalue of some nonlocal operators, J. Funct. Anal. 271 (2016) 2701--2751.

\bibitem{CantrellCosner2003} R.S. Cantrell, C. Cosner, Spatial Ecology via Reaction-Diffusion Equations, Wiley Series in Mathematical and Computational Biology, John Wiley \& Sons, Chichester, 2003.

\bibitem{CMS1} A. Casado-S\'anchez, M. Molina-Becerra, A. Su\'arez, Strong maximum principle for nonlocal diffusion in measure spaces: new characterization and population dynamics applications, Nonlinear Anal. 276 (2027) 114310.

\bibitem{Coville2010} J. Coville, On a simple criterion for the existence of a principal eigenfunction of some nonlocal operators, J. Differential Equations 249 (2010) 2921--2953.

\bibitem{Coville2013} J. Coville, Singular measure as principal eigenfunction of some nonlocal operators, Appl. Math. Lett. 26 (2013) 829--835.

\bibitem{Coville2015} J. Coville, Nonlocal refuge model with a partial control, Discrete Contin. Dyn. Syst. 35 (2015) 1381--1406.

\bibitem{deimling} K. Deimling, Nonlinear Functional Analysis, Springer-Verlag, Berlin, Heidelberg, New York, Tokyo, 1985.

\bibitem{DuNiShi2025} Y. Du, W. Ni, L. Shi, Long-time dynamics of a competition model with nonlocal diffusion and free boundaries: chances of successful invasion, SIAM J. Appl. Math. 85 (2025) 1315--1343.

\bibitem{GMRossi2009} J. Garc\'ia-Meli\'an, J.D. Rossi, A logistic equation with refuge and nonlocal diffusion, Commun. Pure Appl. Anal. 8 (2009) 2037--2053.

\bibitem{GMRossi2009b} J. Garc\'ia-Meli\'an, J.D. Rossi, On the principal eigenvalue of some nonlocal diffusion problems, J. Differential Equations 246 (2009) 21--38.

\bibitem{HetzerNguyenShen2012} G. Hetzer, T. Nguyen, W. Shen, Coexistence and extinction in the Volterra--Lotka competition model with nonlocal dispersal, Commun. Pure Appl. Anal. 11 (2012) 1699--1722.

\bibitem{hutson} V. Hutson, S. Martinez, K. Mischaikow, G.T. Vickers, The evolution of dispersal, J. Math. Biol. 47 (2003) 483--517.

\bibitem{KreinRutman} M.G. Krein, M.A. Rutman, Linear operators leaving invariant a cone in a Banach space, Uspekhi Mat. Nauk 3 (1948) 3--95; English translation: Amer. Math. Soc. Translation 26 (1950). 


\bibitem{LiCovilleWang2017} F. Li, J. Coville, X. Wang, On eigenvalue problems arising from nonlocal diffusion models, Discrete Contin. Dyn. Syst. 37 (2017) 3125--3147.

\bibitem{Murray2002} J.D. Murray, Mathematical Biology I: An Introduction, 3rd ed., Interdisciplinary Applied Mathematics 17, Springer-Verlag, New York, 2002.

\bibitem{RB2022} A. Rodr\'iguez-Bernal, Principal eigenvalue, maximum principles and linear stability for nonlocal diffusion equations in metric measure spaces, Nonlinear Anal. 221 (2022) 112887.

\bibitem{Silvia1} A. Rodr\'iguez-Bernal, S. Sastre-G\'omez, Linear nonlocal diffusion problems in metric measure spaces, Proc. Roy. Soc. Edinburgh Sect. A 146 (2016) 833--863.

\bibitem{RBSG2022} A. Rodr\'iguez-Bernal, S. Sastre-G\'omez, Nonlinear nonlocal reaction-diffusion problem with local reaction, Discrete Contin. Dyn. Syst. 42 (2022) 1731--1765.

\bibitem{Schaefer} H.H. Schaefer, Banach Lattices and Positive Operators, Die Grundlehren der mathematischen Wissenschaften 215, Springer-Verlag, Berlin, Heidelberg, New York, 1974.

\bibitem{ShenXie2015} W. Shen, X. Xie, On principal spectrum points/principal eigenvalues of nonlocal dispersal operators and applications, Discrete Contin. Dyn. Syst. 35 (2015) 1665--1696.

\bibitem{SuWangZhang} Y.-H. Su, X. Wang, T. Zhang, Principal spectral theory and variational characterizations for cooperative systems with nonlocal and coupled diffusion, J. Differential Equations 369 (2023) 94--114.

\bibitem{Sun2021} J.-W. Sun, Effects of dispersal and spatial heterogeneity on nonlocal logistic equations, Nonlinearity 34 (2021) 5552--5581.

\bibitem{Sun2025} J.-W. Sun, On the positive solutions for some diffusive logistic equations, Proc. Amer. Math. Soc. 153 (2025) 171--179.

\bibitem{SunLiWang2015} J.-W. Sun, W.-T. Li, Z.-C. Wang, A nonlocal dispersal logistic equation with spatial degeneracy, Discrete Contin. Dyn. Syst. 35 (2015) 2737--2760.

\bibitem{WangZhang2025} W. Wang, T. Zhang, Approximations of generalized principal eigenvalues for nonlocal dispersal cooperative systems and applications, J. Differential Equations 416 (2025) 113--150.

\bibitem{unbounded} H. Wu, Y.-X. Feng, W.-T. Li, J.-W. Sun, Principal eigenvalue theory of nonlocal dispersal cooperative systems in unbounded domains and applications, J. Differential Equations 445 (2025) 113592.

\end{thebibliography}}
\end{document}